\documentclass{amsart}
\usepackage{amsmath}
\usepackage{amssymb}
\usepackage[margin=2.3cm]{geometry}
\usepackage{graphicx}
\usepackage{float}
\usepackage{pdflscape}
\usepackage{subcaption}
\usepackage{booktabs}

\newtheorem{theorem}{Theorem}[section]
\theoremstyle{remark}
\newtheorem{remark}[theorem]{Remark}
\numberwithin{equation}{section}

\newcommand{\Ki}{K\left(\dfrac{x-X_{i}}{h_{i}}\right)}
\newcommand{\Kisq}{K^{2}\left(\dfrac{x-X_{i}}{h_{i}}\right)}
\newcommand{\Hi}{H\left(\dfrac{y-Y_{i}}{h_{i}}\right)}
\newcommand{\Den}{\sum\limits_{i=1}^{n} \dfrac{1}{h_{i}^{\ell}}\, E K\left(\dfrac{x-X_{i}}{h_{i}}\right)}
\newcommand{\Fdiff}{F_{N,\ell}(y)-F^{x}(y)F_{D,\ell}(y)}

\begin{document}

\title[Recursive kernel conditional distribution and quantile estimators]{Asymptotic Distribution and Variance Reduction of Recursive Kernel Conditional Distribution and Quantile Estimators}

\author{
Manel ElBatoul Merai\\
\small {University of Constantine 1, Brothers Mentouri, Constantine, Algeria}\\
\small \lowercase{manel-elbatoul.merai@doc.umc.edu.dz}
}

\maketitle

\begin{abstract}
This paper investigates the asymptotic distributional properties of a generalized family of recursive double-kernel estimators, indexed by a parameter \(\ell\in[0,1]\), for the conditional distribution function and its associated conditional quantiles under independent and identically distributed observations. Under suitable regularity conditions, we establish the asymptotic normality of both estimators at the rate \(\sqrt{nh_n}\) and derive explicit expressions for their asymptotic variances. A particular emphasis is placed on the influence of the parameter \(\ell\) on estimation efficiency. Specifically, we show that the asymptotic variances of both estimators involve the same multiplicative factor, which characterizes the variance-reduction effect of the recursive procedure and yields an asymptotic variance improvement over the classical non-recursive kernel estimator for polynomial bandwidth sequences. Furthermore, the asymptotic normality of the conditional quantile estimator is established by controlling the fluctuations of the conditional distribution estimator along a sequence of evaluation points converging to the true quantile. These theoretical results provide a basis for asymptotic confidence interval construction. Finally, a Monte Carlo simulation study illustrates the accuracy of the normal approximation and the finite sample performance of the proposed estimators. The numerical results show that the empirical coverage probabilities of the confidence intervals for the conditional distribution function are close to the nominal level, while the recursive estimators exhibit consistently lower mean squared errors than their classical kernel counterpart for the sample sizes and parameter values considered.
\end{abstract}


\section{Introduction}

Modelling the dependence of a response variable $Y$ on a covariate $X$ solely through the conditional mean can be misleading or even infeasible for asymmetric and heavy-tailed data, where $Y$ may fail to have a finite conditional mean. However, the conditional distribution function $F^{x}(y) = P(Y \le y \mid X = x)$ completely characterises the dependence and grants access to the entire conditional law. Estimating the conditional distribution function also provides all the conditional quantiles
\[
q_{\alpha}(x) = \inf\{y \in \mathbb{R} : F^{x}(y) \ge \alpha\}, \qquad \alpha \in (0,1),
\]
which serve as natural tools for constructing prediction intervals, reference curves, and conditional risk measures. Nonparametric kernel estimation of $F^{x}$ and $q_{\alpha}(x)$ traces its origins to early work on conditional empirical processes and kernel distribution estimators: Stute \cite{stute1986} studied conditional empirical processes formed from weighted indicators $\mathbb{I}_{\{Y_{i} \le y\}}$ and established their weak convergence properties, and Samanta \cite{samanta1989} investigated kernel estimators of the conditional distribution function and the associated conditional quantile, deriving their strong consistency and asymptotic normality. Replacing the discontinuous indicator $\mathbb{I}_{\{Y_{i} \le y\}}$ by a smooth distribution function $H$ yields the double-kernel estimator, which is continuous and nondecreasing in $y$ and therefore allows $q_{\alpha}(x)$ to be estimated directly by inversion. This double-kernel approach was subsequently extended to more complex data structures, notably functional covariates and censored responses. For functional covariates, Ferraty, Laksaci and Vieu \cite{ferraty2006} investigated nonparametric estimation of several characteristics of the conditional distribution including the conditional distribution function and conditional quantiles, establishing almost complete convergence rates. Under censoring with functional regressors, Leulmi \cite{leulmi2021} studied local linear estimation of the conditional quantile for right-censored data, and Boustila, Leulmi and Leulmi \cite{boustila2025} analysed a kernel conditional quantile estimator under a twice-censorship model. However, these extensions establish consistency results without quantifying estimation uncertainty..

Asymptotic normality fills this gap allowing efficiency comparisons across competing estimators through their asymptotic variance. For this reason the asymptotic normality of non-recursive conditional distribution and quantile estimators has been the subject of an extensive literature; see, for instance, Berlinet, Gannoun and Matzner-L{\o}ber \cite{berlinet2001} in the finite dimensional setting, and Laksaci, Lemdani and Ould-Sa\"id \cite{laksaci2009} for functional covariates.

In the recursive setting, observations arrive sequentially and the estimate must be updated continuously; recursive kernel estimators address this requirement by smoothing each observation with its own bandwidth $h_{i}$. Introduced for density estimation by Wolverton and Wagner \cite{wolvertonwagner1969}, Yamato \cite{yamato1971}, and Deheuvels \cite{deheuvels1973}, then were extended to regression estimation by Ahmad and Lin \cite{ahmadlin1976} and Devroye and Wagner \cite{devroyewagner1980}, with asymptotic normality under dependence established by Roussas and Tran \cite{roussastran1992}. Amiri \cite{amiri2012} generalized these regression estimators into a family indexed by a parameter $\ell \in [0,1]$. He subsequently established the asymptotic normality of this family for strongly mixing data \cite{amiri2013}, and Amiri, Crambes and Thiam \cite{amiri2014} extended the approach to functional covariates. 

Comparatively, on the other hand recursive kernel estimation of the conditional distribution function and the conditional quantile has received less attention. Bouadjemi \cite{bouadjemi2014} established the asymptotic normality of a recursive kernel estimator of the conditional distribution function, given functional covariates, while recursive kernel estimators of the conditional distribution and conditional quantile for functional ergodic data were studied by Benziadi, Laksaci and Tebboune \cite{benziadi2016} and Bouazza et al. \cite{bouazza2021}. For dependent data under left truncation, Benziadi and Bouazza \cite{benziadi2022} established consistency results for recursive conditional distribution and quantile estimators. In the censoring framework, recursive kernel estimators of the density and conditional density were studied by Khardani and Semmar \cite{khardani2014}, Slaoui and Khardani \cite{slaouikhardani2020}, and Leulmi et al. \cite{leulmi2025}. For independent and identically distributed (i.i.d.) real-valued observations, Merai, Leulmi and Mezhoud \cite{merai2025} recently introduced a recursive double-kernel estimator $F_{n,\ell}(y)$ belonging to the $\ell$-indexed family ($\ell \in [0,1]$), together with the recursive conditional quantile estimator $q_{n,\alpha}(x)$ obtained by inversion. They established almost complete convergence for $F_{n,\ell}$ and $q_{n,\alpha}(x)$, along with their rates of convergence that do not depend on $\ell$.

The asymptotic distributions of these recursive estimators, however, remain unknown. This gap is particularly significant in the recursive setting for three reasons. First, the primary motivation for recursive estimation is online deployment, which requires online uncertainty quantification such as asymptotic confidence intervals. Second, deriving the asymptotic variance is essential to reveal how $\ell$ governs estimation precision and how recursive estimation compares in asymptotic efficiency with its non-recursive counterpart. Third, deriving the limiting distribution of the conditional quantile estimator $q_{n,\alpha}(x)$ requires controlling the fluctuations of $F_{n,\ell}$ along a sequence of evaluation points converging to the true quantile, which goes beyond a pointwise central limit theorem.

 The objective of this paper is to establish the asymptotic normality of both $F_{n,\ell}(y)$ and $q_{n,\alpha}(x)$, so our results are closely related to those of Amiri \cite{amiri2012,amiri2013}. Under double-kernel smoothing, however, the smoothed response $H((y - Y_{i})/h_{i})$ varies with the observation index $i$ through the bandwidth $h_{i}$, so the results of \cite{amiri2013} do not apply directly. While this smoothing ensures that $y \mapsto F_{n,\ell}(y)$ is continuous and nondecreasing allowing inversion to define $q_{n,\alpha}(x)$ its joint interaction with the covariate smoothing must be analysed in both the bias and variance terms. While the main contributions of this paper are as follows. First, we establish the asymptotic normality of $F_{n,\ell}(y)$ for the entire family $\ell \in [0,1]$ (Theorem~2.1). Second, we explicitly quantify the role of $\ell$. Third, we prove the asymptotic normality of the recursive conditional quantile estimator $q_{n,\alpha}(x)$ (Theorem~2.3). A Monte Carlo simulation study for $F_{n,\ell}$ and $q_{n,0.5}$ confirms the accuracy of the normal approximation, the predicted variance reduction across $\ell$, and the empirical coverage of the asymptotic confidence intervals.

The remainder of the paper is organised as follows. Section~2 introduces the recursive estimators and regularity assumptions and states the main asymptotic results. Section~3 presents the simulation study. All proofs are deferred to the Appendix.
\section{The estimator and the main results}\label{sec:main}

Let $(X_{i},Y_{i})$, $i\ge1$, be independent copies of $(X,Y)$, where $X$ has density $f$ and $F^{x}(y)=P(Y\le y\mid X=x)$. The recursive kernel estimator of $F^{x}(y)$ introduced in \cite{merai2025} is defined by
$$ F_{n,\ell}(y) = \dfrac{\sum\limits_{i=1}^{n} \dfrac{1}{h_{i}^{\ell}} \Ki \Hi}{\sum\limits_{i=1}^{n} \dfrac{1}{h_{i}^{\ell}} \Ki},\qquad \ell\in[0,1],$$
where $H(s)=\int_{-\infty}^{s}K_{0}(v)\,dv$, $h_{i}$ is a nonincreasing bandwidth. We need the following assumptions.
\begin{itemize}
\item[(K.1)] $K\ge 0$ is a bounded density with a compact support, $\int u K(u)\,du = 0$, $\int u^{2} K(u)\,du<\infty$.
\item[(K.2)] $K_{0}\ge 0$ is a bounded density, $\int v K_{0}(v)\,dv = 0$, $\int v^{2} K_{0}(v)\,dv<\infty$.
\item[(K.3)] $(h_{n}) \downarrow 0 $, $nh_{n}\to\infty$ and $nh_{n}^{5}\to 0 $.
\item[(K.4)] $\beta_{n,r}=\dfrac{1}{n}\sum\limits_{i=1}^{n}\left(\dfrac{h_{i}}{h_{n}}\right)^{r} \longrightarrow \beta_{r}<\infty$ for $r\in ] -\infty, 3 ]$.
\item[(K.5)] the function $G(s,z)=f(s)F^{s}(z) \in C^{2}$ with bounded second order partial derivatives.
\item[(K.6)] $f \in C^{2}$ is bounded, continuous at $x$, and $f(x)>0$, $|f''(s)|\le M$ for all $s$.
\end{itemize}

\begin{theorem}\label{thm}
Under assumptions (K.1)--(K.6),
$$\sqrt{nh_{n}}\left(F_{n,\ell}(y)-F^{x}(y)\right)\longrightarrow\mathcal{N}\left(0,\sigma_{\ell}^{2}\right),\quad\text{in law, as } n\to\infty,$$
where
$$\sigma_{\ell}^{2}=\frac{\beta_{1-2\ell}}{\beta_{1-\ell}^{2}}\cdot\frac{F^{x}(y)\left(1-F^{x}(y)\right)}{f(x)}\int K^{2}(u)\,du.$$
\end{theorem}

\begin{remark}\label{rem:bw}
For $h_{n}=c_{0}n^{-a}$ with $0<c_{0}\le 1$, we have $\beta_{r}=\dfrac{1}{1-ar}$ whenever $ar<1$, so (K.3) and (K.4) hold for $\frac{1}{5}<a<\frac{1}{3}$, and
$$\sigma_{\ell}^{2}=\frac{F^{x}(y)\left(1-F^{x}(y)\right)\int K^{2}(u)\,du}{f(x)}\cdot\frac{\left(1+a(\ell-1)\right)^{2}}{1+a(2\ell-1)}.$$
For $\ell=1$ the last factor is $1/(1+a)$ and for $\ell=0$ it is $1-a$. Moreover, the conclusion of Theorem \ref{thm} remains valid for every $\frac{1}{5}<a<\frac{1}{3}$.
\end{remark}

\subsection*{The recursive kernel conditional quantile}
For $\alpha\in(0,1)$, the conditional quantile of order $\alpha$ of $Y$ given $X=x$ is
$$q_{\alpha}(x)=\inf\left\{y\in\mathbb{R}:\ F^{x}(y)\ge\alpha\right\},$$
and its recursive estimator is obtained by inverting $F_{n,\ell}$:
$$q_{n,\alpha}(x)=\inf\left\{y\in\mathbb{R}:\ F_{n,\ell}(y)\ge\alpha\right\}.$$
Since $H$ is a continuous distribution function, $y\mapsto F_{n,\ell}(y)$ is continuous and nondecreasing, hence $q_{n,\alpha}(x)$ is well defined. We need the following additional assumption.
\begin{itemize}
\item[(K.7)] $y\mapsto F^{x}(y)$ is differentiable at $q_{\alpha}(x)$, with derivative $f^{x}\left(q_{\alpha}(x)\right)>0$.
\end{itemize}
By the continuity of $F^{x}$ given by (K.5), $F^{x}\left(q_{\alpha}(x)\right)=\alpha$.

\begin{theorem}\label{thmq}
Under assumptions (K.1)--(K.7),
$$\sqrt{nh_{n}}\left(q_{n,\alpha}(x)-q_{\alpha}(x)\right)\longrightarrow\mathcal{N}\left(0,\sigma_{\ell,\alpha}^{2}\right),\quad\text{in law, as } n\to\infty,$$
where
$$\sigma_{\ell,\alpha}^{2}=\frac{\beta_{1-2\ell}}{\beta_{1-\ell}^{2}}\cdot\frac{\alpha(1-\alpha)}{f(x)\left(f^{x}\left(q_{\alpha}(x)\right)\right)^{2}}\int K^{2}(u)\,du.$$
\end{theorem}

\begin{remark}
For $h_{n}=c_{0}n^{-a}$, the factor $\beta_{1-2\ell}/\beta_{1-\ell}^{2}=\left(1+a(\ell-1)\right)^{2}/\left(1+a(2\ell-1)\right)$ is the same as for $F_{n,\ell}$: the recursive kernel quantile estimator inherits the variance reduction of the recursive kernel conditional distribution estimator. Theorem \ref{thmq} gives the asymptotic confidence interval
$$q_{n,\alpha}(x)\pm z_{1-\gamma/2}\,\frac{\widehat{\sigma}_{\ell,\alpha}}{\sqrt{nh_{n}}},$$
where $\widehat{\sigma}_{\ell,\alpha}$ is obtained by replacing $f(x)$ and $f^{x}\left(q_{\alpha}(x)\right)$ by consistent estimators, for instance the recursive density estimator $\sum\limits_{i=1}^{n}h_{i}^{-\ell}K\left(\frac{x-X_{i}}{h_{i}}\right)\big/\sum\limits_{i=1}^{n}h_{i}^{1-\ell}$ and the derivative of $y\mapsto F_{n,\ell}(y)$ at $q_{n,\alpha}(x)$.
\end{remark}

\section{Simulation study}\label{sec:sim}

In this section, we examine the finite sample behaviour of $F_{n,\ell}(y)$ and $q_{n,0.5}(x)$ evaluate the accuracy of the normal approximations given by Theorems \ref{thm} and \ref{thmq}, and compare their empirical mean squared errors with those of their classical kernel counterparts. We consider the model
$$Y=2\sin(X)+\varepsilon,$$
where $ X\sim\mathcal{N}(0,1)$, and  $\varepsilon\sim\mathcal{N}\left(0,(0.5)^{2}\right)$ are independent.

Hence $F^{x}(y)=\Phi\left(\frac{y-2\sin x}{0.5}\right)$, where $\Phi$ denotes the standard normal distribution function. 

The kernels $K$ and $K_{0}$ are both the Epanechnikov kernel,

\[u\longmapsto\dfrac34\,(1-u^2)\,\mathbb I_{\{|u|\le1\}},\]
and the bandwidths are $h_i=c\,i^{-1/4}$ with $c>0$ and $i = 1,...,n$, which satisfy (K.3) and (K.4) for every $\ell\in[0,1]$. 


For each $n\in\{100,500,2000\}$ and $\ell\in\{0,1/2,1\}$, we generate $2000$ samples and compute
$$T_{n, \ell} = \sqrt{nh_{n}}\,\frac{F_{n,\ell}(y)-F^{x}(y)}{\sigma_{\ell}},\qquad
\sigma_{\ell}^{2}=\frac{F^{x}(y)\left(1-F^{x}(y)\right)\int K^{2}(u)\,du}{f(x)}\cdot\frac{\beta_{(1-2 \ell)}}{\beta^{2}_{(1- \ell)}},$$

and, for the conditional median ($\alpha = 0.5$),
$$
S_{n,\ell} = \sqrt{nh_{n}}\,\frac{q_{n,0.5}(x) - q_{0.5}(x)}{\sigma_{\ell,0.5}}, \qquad \sigma_{\ell,0.5}^2= \dfrac{0.25\int K^2}{f(x)\,\{f^{x}(q_{0.5}(x))\}^2}\cdot\frac{\beta_{(1-2 \ell)}}{\beta^{2}_{(1- \ell)}},$$

we report the histogram and the normal Q--Q plot of $T_{n,\ell}$, the Pearson kurtosis, together with the empirical coverage of the $95\%$ asymptotic confidence interval
\[F_{n,\ell}(y)\pm1.96\,\frac{\sigma_\ell}{\sqrt{nh_n}},\]
computed with the true variance.

\subsection*{Asymptotic normality}
Figures~\ref{fig:0}--\ref{fig:2} display the histograms (top row) and normal Q--Q plots (bottom row) of $T_{n,\ell}$ for $\ell = 0, 0.5, 1$, while Figures~\ref{fig:3}--\ref{fig:5} display the corresponding plots for the standardized conditional median $S_{n,\ell}$, all for $n = 100, 500, 2000$ based on $2000$ replications.
In all three cases, the
standardised statistics are close to $\mathcal N(0,1)$ in their central part. The approximation is
particularly good for the conditional median, whose distribution is nearly
symmetric. For the conditional distribution function, as $n=100$, departures appear in the
tails: the left tail is heavier than the normal one, while the right tail is cut off near $1.9$. The fit improves markedly for $n=500$ and $n=2000$, with only slight departures in the tails. The kurtosis of $F^{x}(y)$ goes from about $3.5$ for $n=100$ to about $3.0$ for $n=2000$
(Table 1), and that of the median from about $3.4$ to $2.9$ (Table 2). Overall, these results support the asymptotic normality stated in Theorem~\ref{thm}.

\subsection*{Confidence intervals}
\begin{figure}[H]
\centering
{\includegraphics[width=0.52\linewidth]{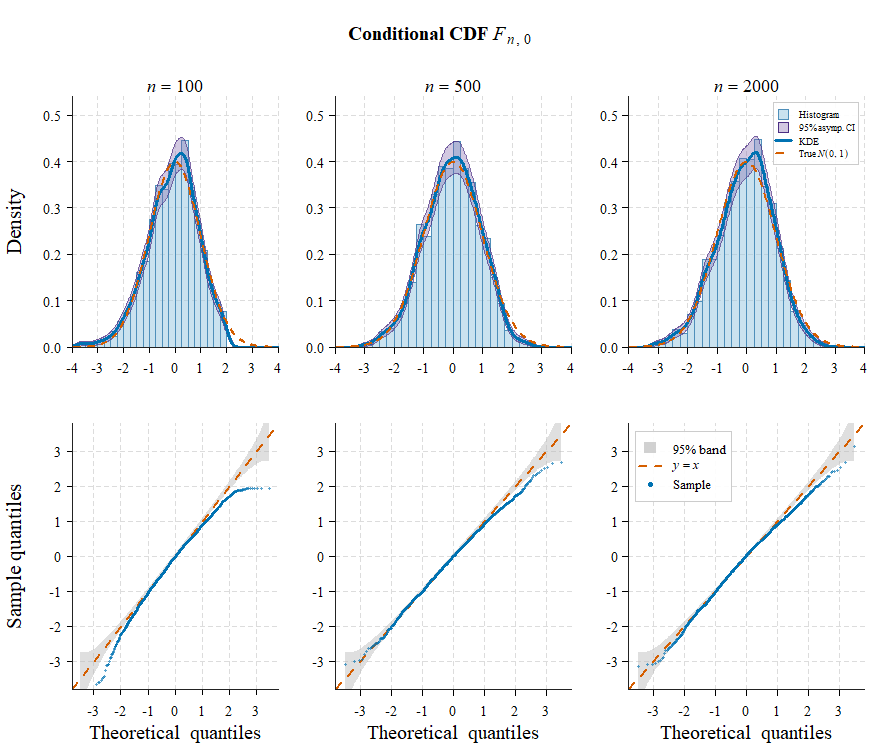}}
\caption{Histograms and normal Q--Q plots of the standardized recursive estimator for $F_{n,\ell}(y)$ with $\ell = 0$ and $n = 100, 500, 2000$.}\label{fig:0}
\end{figure}

\begin{figure}[H]
\centering
{\includegraphics[width=0.52\linewidth]{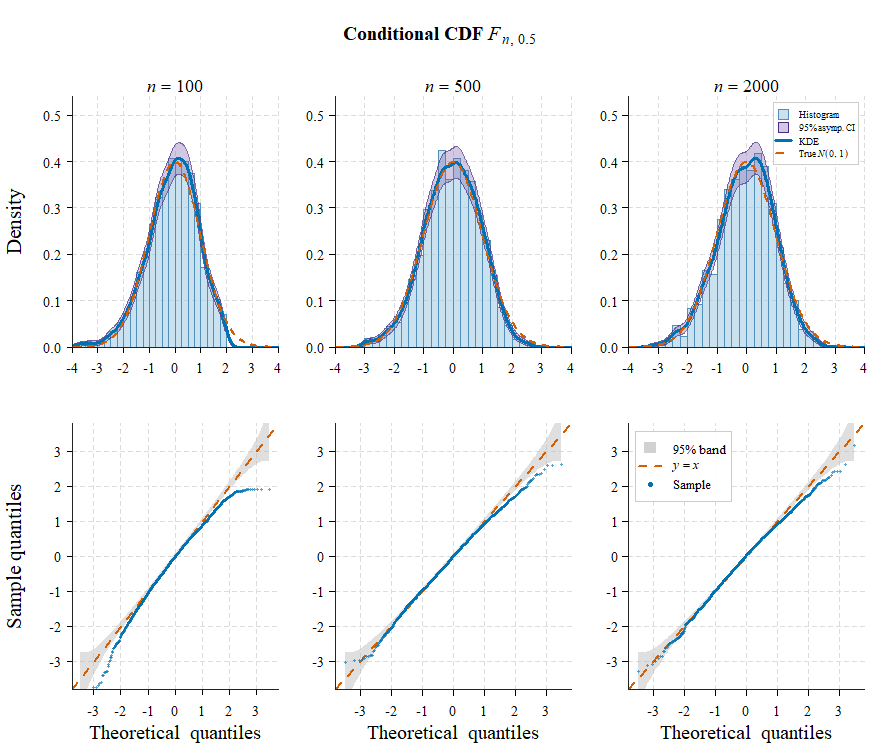}}
\caption{Histograms and normal Q--Q plots of the standardized recursive estimator for $F_{n,\ell}(y)$ with $\ell = 0.5$ and $n = 100, 500, 2000$.}\label{fig:1}
\end{figure}

\begin{figure}[H]
\centering
\makebox[\linewidth][c]{\includegraphics[width=0.52\linewidth]{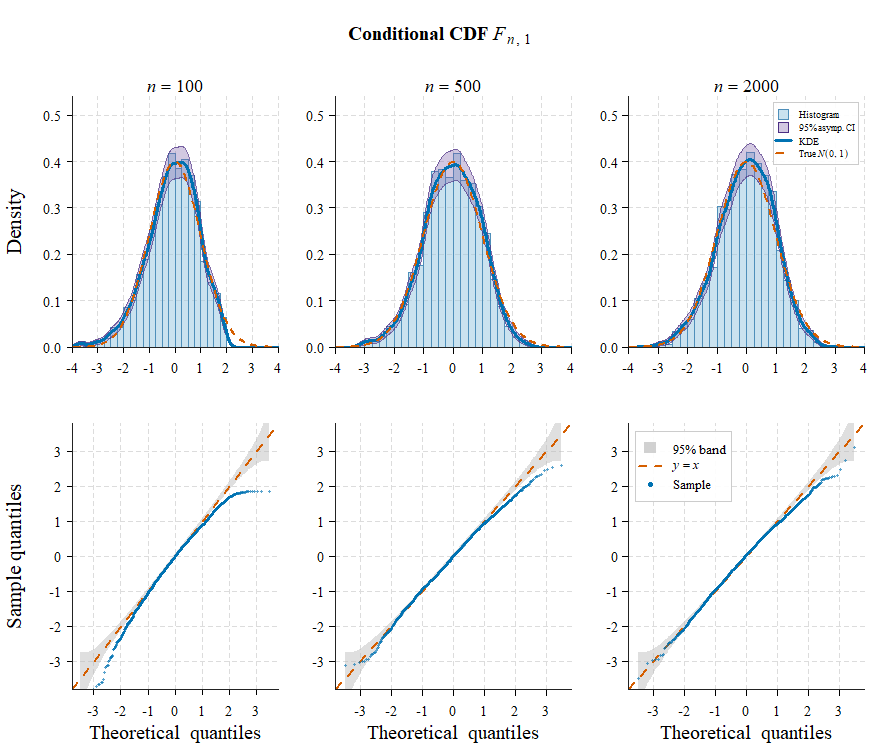}}
\caption{Histograms and normal Q--Q plots of the standardized recursive estimator for $F_{n,\ell}(y)$ with $\ell = 1$ and $n = 100, 500, 2000$.}\label{fig:2}
\end{figure}

\begin{figure}[H]
\centering
\makebox[\linewidth][c]{\includegraphics[width=0.52\linewidth]{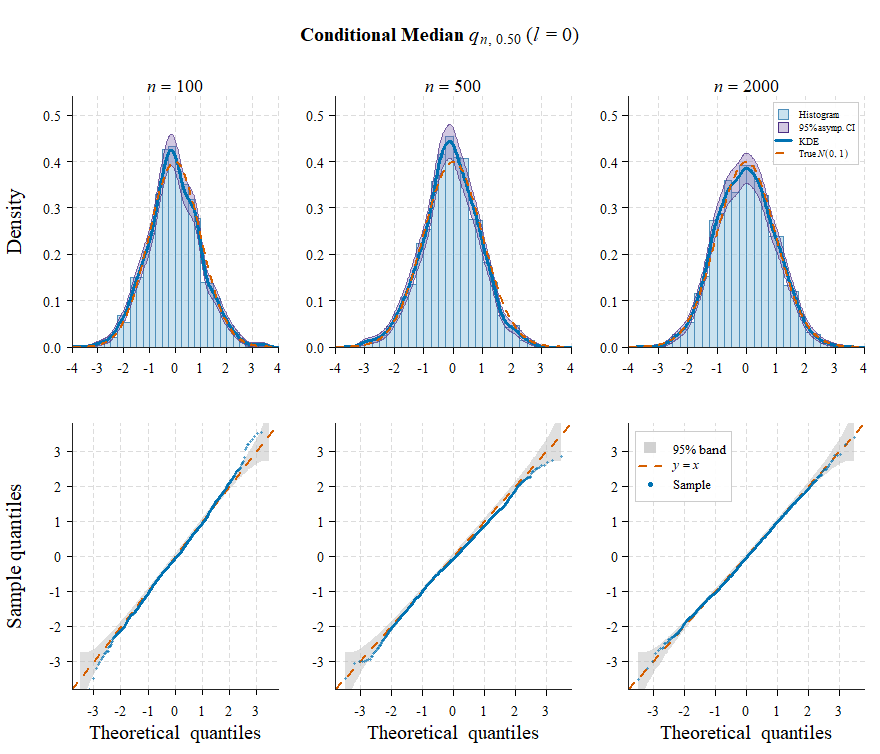}}
\caption{Histograms and normal Q--Q plots of the standardized recursive estimator for conditional median with $\ell = 0$ and $n = 100, 500, 2000$.}\label{fig:3}
\end{figure}

\begin{figure}[H]
\centering
\makebox[\linewidth][c]{\includegraphics[width=0.52\linewidth]{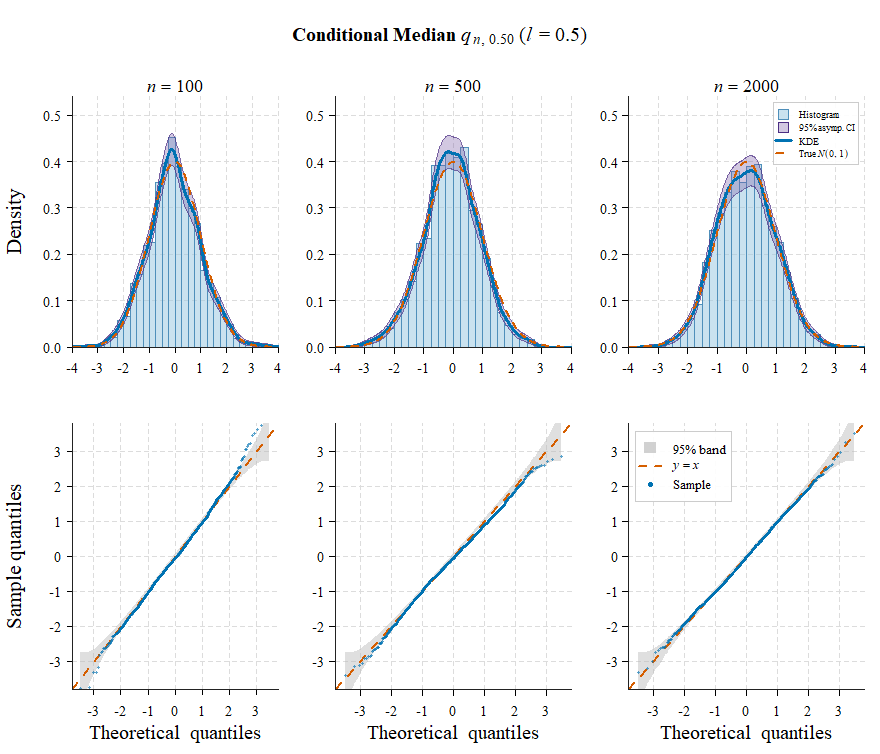}}
\caption{Histograms and normal Q--Q plots of the standardized recursive estimator for conditional median with $\ell = 0.5$ and $n = 100, 500, 2000$.}\label{fig:4}
\end{figure}

\begin{figure}[H]
\centering
\makebox[\linewidth][c]{\includegraphics[width=0.52\linewidth]{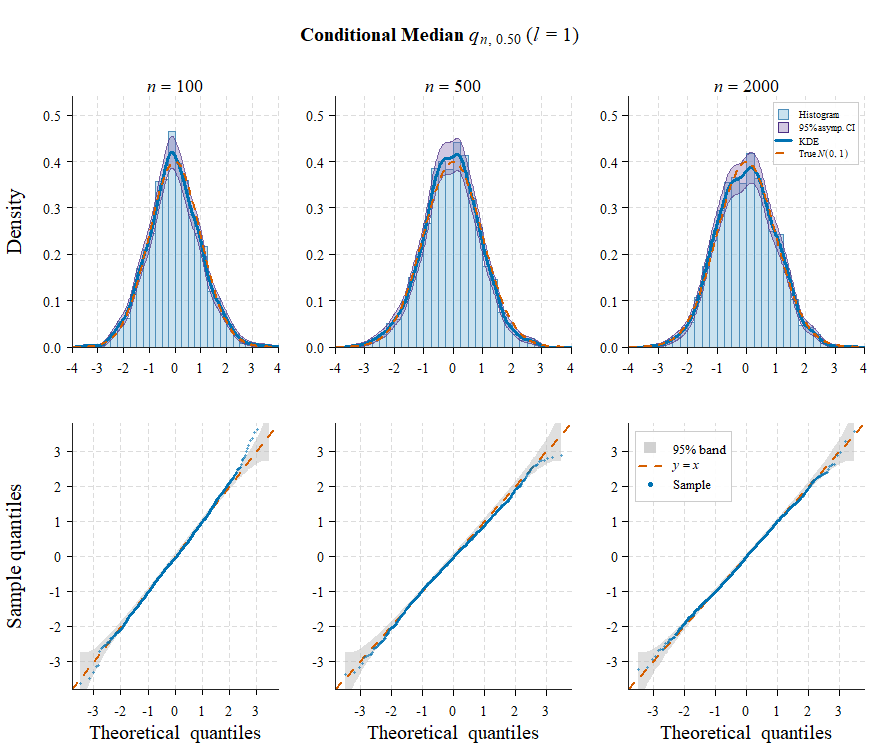}}
\caption{Histograms and normal Q--Q plots of the standardized recursive estimator for conditional median with $\ell = 1$ and $n = 100, 500, 2000$.}\label{fig:5}
\end{figure}

The empirical coverage of the $95\%$ asymptotic intervals, computed with the true
variance, lies between $95.5\%$ and $96.4\%$ for the distribution function and between $93.8\%$ and $95.8\%$ for the median, close to the
nominal level. In Figures~\ref{fig:0}--\ref{fig:5}, the shaded band in the top row is a
pointwise $95\%$ band for the density of the corresponding standardized statistic ($T_{n,\ell}$ or $S_{n,\ell}$), the $\mathcal N(0,1)$
density lies within or near it, mainly departing in the tails.


\begin{table}[H]
  \centering
  \caption{Pearson kurtosis coefficients for conditional distribution function}
  \label{tab:kurtosis}
  \begin{tabular}{rcccc}
    \toprule
    $n$ & Classical kernel & Recursive $\ell = 0$ & Recursive $\ell = 0.5$ & Recursive $\ell = 1$ \\
    \midrule
    100  & 3.439 & 3.548 & 3.549 & 3.533 \\
    500  & 2.922 & 2.891 & 2.926 & 2.957 \\
    2000 & 3.055 & 3.021 & 2.989 & 2.974 \\
    \bottomrule
  \end{tabular}
\end{table}

\begin{table}[H]
  \centering
  \caption{Pearson kurtosis coefficients for conditional median}
  \label{tab:kurtosis_2}
  \begin{tabular}{rcccc}
    \toprule
    $n$ & Classical kernel & Recursive $\ell = 0$ & Recursive $\ell = 0.5$ & Recursive $\ell = 1$ \\
    \midrule
    100  & 3.740 & 3.479 & 3.446 & 3.387 \\
    500  & 3.137 & 3.184 & 3.173 & 3.203 \\
    2000 & 2.947 & 2.889 & 2.883 & 2.899 \\
    \bottomrule
  \end{tabular}
\end{table}

\subsection*{Mean squared error.}
To evaluate the finite-sample accuracy of the proposed method, we generate $k = 2000$ independent replications of the classical kernel estimators
\[
F_{n}(y) = \frac{\sum_{i=1}^{n} K\!\left(\dfrac{x - X_{i}}{h_{n}}\right) H\!\left(\dfrac{y - Y_{i}}{h_{n}}\right)}{\sum_{i=1}^{n} K\!\left(\dfrac{x - X_{i}}{h_{n}}\right)},
\qquad \quad q^{CK}_{n,\alpha}(x)=\inf\left\{y\in\mathbb{R}:\ F_{n}(y)\ge\alpha\right\}.\]
(computed with the final bandwidth $h_{n}$) and the recursive double-kernel estimator $F_{n,\ell}(y)$ introduced in Section~\ref{sec:main} for $\ell \in \{0, 0.5, 1\}$, at sample sizes $n \in \{100, 500, 2000\}$. We then compare their empirical mean squared error (EMSE), defined by
\[
\mathrm{EMSE} = \frac{1}{k}\sum_{j=1}^{k}\bigl(F_{n,\ell}^{(j)}(y) - F^{x}(y)\bigr)^{2}, \qquad \quad \mathrm{EMSE} = \frac{1}{k}\sum_{j=1}^{k}\bigl(q_{n,\alpha}^{(j)}(x) - q_{\alpha}(x)\bigr)^{2}
\]
where $F^{x}(y)$ and $F_{n,\ell}^{(j)}(y)$ denote the true conditional distribution function and its recursive kernel estimate obtained from the $j$-th replication at the fixed point $(x, y)$, respectively (with the analogous definition for $F_{n}(y)$ and for the conditional median estimators $q_{n,0.5}(x)$ and $q_{n,0.5}^{\mathrm{CK}}(x)$). The resulting values are reported in Tables~\ref{tab:mse} and~\ref{tab:mse_2}. For both the conditional distribution function and the conditional median, the EMSE decreases steadily as $n$ increases across all estimators, and the recursive family consistently outperforms the classical kernel estimator in every case considered.

\begin{table}[H]
  \centering
  \caption{Mean squared error (MSE) for CDF.}
  \label{tab:mse}
  \begin{tabular}{rcccc}
    \toprule
    $n$ & Classical kernel & Recursive $\ell = 0$ & Recursive $\ell = 0.5$ & Recursive $\ell = 1$ \\
    \midrule
    100  & 0.024449 & 0.016462 & 0.017038 & 0.017962 \\
    500  & 0.006721 & 0.004659 & 0.004823 & 0.005124 \\
    2000 & 0.002496 & 0.001779 & 0.001813 & 0.001901 \\
    \bottomrule
  \end{tabular}
\end{table}

\begin{table}[H]
  \centering
  \caption{Mean squared error (MSE) for conditional median.}
  \label{tab:mse_2}
  \begin{tabular}{rcccc}
    \toprule
    $n$ & Classical kernel & Recursive $\ell = 0$ & Recursive $\ell = 0.5$ & Recursive $\ell = 1$ \\
    \midrule
    100  & 0.052858 & 0.037803 & 0.038339 & 0.040171 \\
    500  & 0.014186 & 0.010226 & 0.010519 & 0.011112 \\
    2000 & 0.005294 & 0.003959 & 0.004032 & 0.004221 \\
    \bottomrule
  \end{tabular}
\end{table}

\appendix
\section*{Appendix: proofs}

\subsection*{Proof of Theorem \ref{thm}}
\setcounter{equation}{0}
\renewcommand{\theequation}{A.\arabic{equation}}
\setcounter{theorem}{0}
\renewcommand{\thetheorem}{A.\arabic{theorem}}

Set
$$F_{N,\ell}(y) = \dfrac{\sum\limits_{i=1}^{n} \frac{1}{h_{i}^{\ell}} \Ki \Hi}{\Den}
\qquad\text{and}\qquad
F_{D,\ell}(y) = \dfrac{\sum\limits_{i=1}^{n} \frac{1}{h_{i}^{\ell}} \Ki}{\Den}.$$
Since $F_{n,\ell}(y)= \dfrac{F_{N,\ell}(y)}{F_{D,\ell}(y)}$, our result will be obtained from the following decomposition
\begin{align*}
\sqrt{nh_{n}}\left(F_{n,\ell}(y)-F^{x}(y)\right)
&=\frac{\sqrt{nh_{n}}}{F_{D,\ell}(y)}\Big[\left(\Fdiff\right)-E\left(\Fdiff\right)\Big]\\
&\quad+\frac{\sqrt{nh_{n}}}{F_{D,\ell}(y)}\,E\left(\Fdiff\right)
:=\frac{1}{F_{D,\ell}(y)}\left(I_{1}+I_{2}\right).
\end{align*}

\medskip
\noindent\textbf{For the term $F_{D,\ell}(y)$.} We have $E\left(F_{D,\ell}(y)\right)=1$ and, since the $X_{i}$ are independent,
\begin{align*}
Var \left(F_{D,\ell}(y)\right)
&=\left(\Den\right)^{-2}\sum_{i=1}^{n}Var \left(\frac{1}{h_{i}^{\ell}}\Ki\right)\\
&\le\left(\Den\right)^{-2}\sum_{i=1}^{n}\frac{1}{h_{i}^{2\ell}}E\Kisq\\
&\le\frac{\sum_{i=1}^{n}h_{i}^{1-2\ell} \dfrac{1}{h_{i}}\int K^{2}\left(\dfrac{u}{h_{i}}\right)f (x-u)\,du}{\left( \sum_{i=1}^{n}\dfrac{h_{i}^{1-\ell}}{h_{i}}\int K \left(\dfrac{u}{h_{i}}\right)f (x-u)\,du \right)^{2}}
\end{align*}
the use of Bochner's theorem and Toeplitz lemma [\cite{amiri2010rates}, Lemma 6.1] give,

\begin{align*}
Var \left(F_{D,\ell}(y)\right)
&\le \frac{\beta_{(1-2 \ell)} f(x)\int K^{2}(u)\,du}{\beta^{2}_{(1- \ell)} f^{2}(x)}\cdot\frac{h_{n}^{1-2\ell}}{nh_{n}^{2-2\ell}} \le \frac{C}{nh_{n}}.
\end{align*}
Chebyshev inequality gives then
$$\lim_{n\to\infty}F_{D,\ell}(y)=1,\quad\text{in probability.}$$

\medskip
\noindent\textbf{For the first term,}
\begin{align*}
I_{1} & = \sqrt{nh_{n}}  \Big[\left(\Fdiff\right)-E\left(\Fdiff\right)\Big]\\ &=\sqrt{nh_{n}}\left[\dfrac{\sum\limits_{i=1}^{n} \dfrac{1}{h_{i}^{\ell}} \Ki \left(\Hi - F^{x}(y)\right)}{\Den}-E\left(\dfrac{\sum\limits_{i=1}^{n} \dfrac{1}{h_{i}^{\ell}} \Ki \left(\Hi - F^{x}(y)\right)}{\Den}\right)\right]\\
&=\sum_{i=1}^{n}W_{i},
\end{align*}
where
\begin{multline*}
W_{i}=\dfrac{\sqrt{nh_{n}}\,h_{i}^{-\ell}}{\Den} \left[\Ki\left(\Hi-F^{x}(y)\right)-E\left(\Ki\left(\Hi-F^{x}(y)\right)\right)\right].
\end{multline*}

Using Bochner's theorem and Toeplitz lemma [\cite{amiri2010rates}, Lemma 6.1], yield
$$ \dfrac{1}{n} \sum_{i=1}^{n} \left( \dfrac{h_{i}}{h_{n}}\right)^{1- \ell} \dfrac{1}{h_{i}} E\Ki \longrightarrow \beta_{(1- \ell)} f(x) > 0. $$

Dividing by $\beta_{n,1-\ell} \to \beta_{1-\ell} \ge 1$, we get for any  $c \in (0, f(x))$ and $n$ large enough

$$\sum_{i=1}^{n} h_i^{-\ell} E \Ki \ge c\, n h_n^{1-\ell} \beta_{n,1-\ell} > 0.$$

By assumption (K.1), $0\le H\le 1$, $h_{i}^{-\ell}\le h_{n}^{-\ell}$, we have

$$|W_{i}| \le \frac{2\|K\|_{\infty}\sqrt{nh_{n}}\,h_{n}^{-\ell}}{cnh_{n}^{1-\ell}\beta_{n,1-\ell} }=\frac{2\|K\|_{\infty}}{c\sqrt{nh_{n}}\,\beta_{n,1-\ell}}.$$

For fixed $n$, the $W_{i}$ are independent and centred, 
\begin{align*}
 Var\left(\sum_{i=1}^{n} W_{i}\right) & = \sum_{i=1}^{n}E\left(W_{i}^{2}\right)
  = \sum_{i=1}^{n} \dfrac{nh_{n} \,h_{i}^{-2\ell}}{\left[ \Den \right]^{2}} Var \left( \Ki\left(\Hi-F^{x}(y)\right) \right)\\
 & = nh_{n}Var \left( F_{N,\ell}(y) - F^{x}(y) F_{D, \ell}(y) \right).
 \end{align*}

Lindeberg condition is satisfied, indeed, bounding each $W_{i}^{2}$ by the square of this bound,
\begin{align*}
&\sum_{i=1}^{n}\frac{1}{nh_{n}Var \left(\Fdiff\right)}E\left(W_{i}^{2}\,\mathbb{I}_{\left\{|W_{i}|>\varepsilon\sqrt{nh_{n}Var \left(\Fdiff\right)}\right\}}\right)\\
&\qquad\le\frac{4\|K\|_{\infty}^{2}}{c^{2}\,nh_{n}\,\beta_{n,1-\ell}^{2}\;nh_{n}Var \left(\Fdiff\right)}\sum_{i=1}^{n}P\left(|W_{i}|>\varepsilon\sqrt{nh_{n}Var \left(\Fdiff\right)}\right),
\end{align*}
and Chebyshev inequality gives then
\begin{align}
&\sum_{i=1}^{n}\frac{1}{nh_{n}Var \left(\Fdiff\right)}E\left(W_{i}^{2}\,\mathbb{I}_{\left\{|W_{i}|>\varepsilon\sqrt{nh_{n}Var \left(\Fdiff\right)}\right\}}\right)\nonumber\\
&\qquad\le\frac{4\|K\|_{\infty}^{2}}{c^{2}\,nh_{n}\,\beta_{n,1-\ell}^{2}\;nh_{n}Var \left(\Fdiff\right)}\sum_{i=1}^{n}\frac{E\left(W_{i}^{2}\right)}{\varepsilon^{2}\,nh_{n}Var \left(\Fdiff\right)}\nonumber\\
&\qquad=\frac{4\|K\|_{\infty}^{2}}{c^{2}\varepsilon^{2}\,\beta_{n,1-\ell}^{2}}\cdot\frac{1}{n^{2}h^{2}_{n}Var \left(\Fdiff\right)}.\label{lind}
\end{align}
Now, we have
\begin{align*}
Var \left(\Fdiff\right)
&=Var \left( \dfrac{\sum\limits_{i=1}^{n} \dfrac{1}{h_{i}^{\ell}} \Ki \left(\Hi - F^{x}(y)\right)}{\Den} \right)\\
&=\left(\Den\right)^{-2}\sum_{i=1}^{n}Var \left(\frac{1}{h_{i}^{\ell}}\Ki\left(\Hi - F^{x}(y)\right)\right).
\end{align*}

To obtain the exact limit, write
\begin{align*}
Var \left(\sum\limits_{i=1}^{n}\frac{1}{h_{i}^{\ell}}\Ki\left(\Hi - F^{x}(y)\right)\right)
&=\sum\limits_{i=1}^{n}h_{i}^{-2\ell}E\left(\Kisq\left(\Hi - F^{x}(y)\right)^{2}\right)\\
&\quad-\sum\limits_{i=1}^{n} h_{i}^{-2\ell}\left(E\left(\Ki\left(\Hi - F^{x}(y)\right)\right)\right)^{2},
\end{align*}

By the change of variable $u=\dfrac{x-t}{h_{i}}$ and the second-order Taylor
expansion of $f$ around $x$, 

and since $\left|\Hi-F^{x}(y)\right|\le1$, the last term is therefore bounded by
$$h_{i}^{-2\ell}\left(E\Ki\right)^{2}
=h_{i}^{2-2\ell}\left(f(x)+O(h_{i}^{2})\right)^{2}
=h_{i}^{1-2\ell}\,O(h_{i}).$$

We now consider the first term. By conditioning on $X_{i}$, and by Tonelli theorem, we obtain
$$E\left(H\left(\frac{y-Y}{h_{i}}\right)\Bigm| X=x-h_{i}u \right)=\int\int K_{0}(v)\,\mathbb{I}_{\left\{t\le y-h_{i}v\right\}}\,dv\,dF^{x-h_{i}u}(t)=\int K_{0}(v)F^{x-h_{i}u}(y-h_{i}v)\,dv,$$
Moreover, since $H^{2}$ is the distribution function with density $2K_{0}H$, in the same way
$$E\left(H^{2}\left(\frac{y-Y}{h_{i}}\right)\Bigm| X= x-h_{i}u \right)=\int 2K_{0}(v)H(v)F^{x-h_{i}u}(y-h_{i}v)\,dv.$$
So, under assumption (K.5), (K.3), we apply the dominated convergence theorem

$$ \lim\limits_{i \to \infty} \int K^{2}(u) F^{x}(y) E\left(H\left(\frac{y-Y}{h_{i}}\right)\Bigm| X=x-h_{i}u \right) f(x-h_{i}u) du = \int \int K^{2}(u)  K_{0}(v) F^{x}(y) G(x,y) dv du, $$

$$\lim\limits_{i \to \infty} \int K^{2}(u) E\left(H^{2}\left(\frac{y-Y}{h_{i}}\right)\Bigm| X= x-h_{i}u \right)f(x-h_{i}u) du = \int \int K^{2}(u)  2K_{0}(v)H(v) G(x, y)\,dv du $$

Bochner's theorem and Toeplitz lemma [\cite{amiri2010rates}, Lemma 6.1] can be applied and provides
$$\lim_{n\to\infty} \dfrac{1}{n}\sum\limits_{i=1}^{n} \left( \dfrac{h_{i}}{h_{n}}\right)^{1- 2 \ell} \dfrac{1}{h_{i}} E\left(\Kisq\left(\Hi - F^{x}(y)\right)^{2}\right)= \beta_{1-2 \ell}f(x)F^{x}(y)\left(1-F^{x}(y)\right)\int K^{2}(u)\,du,$$
Therefore, under (K.4), we get
$$\lim_{n\to\infty}nh_{n}Var \left(\Fdiff\right) =\frac{\beta_{1-2\ell}}{\beta_{1-\ell}^{2}}\cdot\frac{F^{x}(y)\left(1-F^{x}(y)\right)}{f(x)}\int K^{2}(u)\,du<\infty.$$
Consequently, under assumption (K.3),
Since $0<F^{x}(y)<1$ and $f(x)>0$, we have
\[
\sigma_{\ell}^{2}
=\frac{\beta_{1-2\ell}}{\beta_{1-\ell}^{2}}
\cdot\frac{F^{x}(y)(1-F^{x}(y))}{f(x)}
\int K^{2}(u)\,du>0.
\]
Hence, by the above convergence, \eqref{lind} gives

$$\sum_{i=1}^{n}\frac{1}{nh_{n}Var \left(\Fdiff\right)}E\left(W_{i}^{2}\,\mathbb{I}_{\left\{|W_{i}|>\varepsilon\sqrt{nh_{n}Var \left(\Fdiff\right)}\right\}}\right)\le\frac{C}{nh_{n}},\qquad C<\infty.$$
So
$$\lim_{n\to\infty}\sum_{i=1}^{n}\frac{1}{nh_{n}Var \left(\Fdiff\right)}E\left(W_{i}^{2}\,\mathbb{I}_{\left\{|W_{i}|>\varepsilon\sqrt{nh_{n}Var \left(\Fdiff\right)}\right\}}\right)=0.$$
Thus central limit theorem gives
$$I_{1}\longrightarrow\mathcal{N}\left(0,\sigma_{\ell}^{2}\right),\quad\text{in law, as } n\to\infty.$$
where $$ \sigma_{\ell}^{2} = \frac{\beta_{1-2\ell}}{\beta_{1-\ell}^{2}}\cdot\frac{F^{x}(y)\left(1-F^{x}(y)\right)}{f(x)}\int K^{2}(u)\,du $$
 
\medskip
\noindent\textbf{Now for the second term $I_{2}$,} we have
\begin{align*}
&E\left(\Fdiff\right)\\
&\quad=E\left(\dfrac{\sum\limits_{i=1}^{n} \dfrac{1}{h_{i}^{\ell}} \Ki \Hi}{\Den}-\dfrac{F^{x}(y)\sum\limits_{i=1}^{n} \dfrac{1}{h_{i}^{\ell}} \Ki}{\Den}\right)\\
&\quad=\left(\Den\right)^{-1}\sum_{i=1}^{n}\dfrac{1}{h_{i}^{\ell}}E\left(\Ki\left(E\left(\Hi\Bigm| X_{i}\right)-F^{x}(y)\right)\right).
\end{align*}

By the change of variable $t=\dfrac{x-u}{h_{i}}$, and setting $ G(x,y)=f(x)F^x(y)$, we have
\begin{align*}
&\sum_{i=1}^{n} \dfrac{1}{h_{i}^{\ell}} E\left(\Ki\left(E\left(\Hi\Bigm| X_{i}\right)-F^{x}(y)\right)\right)\\
\qquad & = \sum_{i=1}^{n} h_{i}^{1 - \ell} \int \int K(t) K_{0}(v) \big[ F^{x-th_{i}} ( y-h_{i}v) - F^{x}(y) \big] f(x-h_{i}t)\,dv dt\\
\qquad & = \sum_{i=1}^{n} h_{i}^{1 - \ell} \int \int K(t) K_{0}(v)  \big[ G(x-th_{i}, y-h_{i}v) - F^{x}(y) f(x-h_{i}t) \big] \,dv dt 
\end{align*}

By the second-order Taylor expansion of \(G\) around \((x,y)\), we obtain
\[
\begin{aligned}
G(x-h_i t,y-h_i v)
={}&G(x,y)-h_i t\,\dfrac{\partial G}{\partial x} (x,y)
-h_i v\,\dfrac{\partial G}{\partial y}(x,y)\\
&+\frac{h_i^2}{2}
\left[
t^2\dfrac{\partial^2 G}{\partial x^2}(x- h_{i} \theta,y - h_{i} \theta)
+2tv\dfrac{\partial^2 G}{\partial x \partial y}(x- h_{i} \theta,y - h_{i} \theta)
+v^2\dfrac{\partial^2 G}{\partial y^2}(x- h_{i} \theta,y - h_{i} \theta)
\right]
\end{aligned}
\]

where $\theta \in [0,1]$. Similarly expanding \(f\) around \((x)\) to second order. The dominated convergence theorem and Toeplitz lemma [\cite{amiri2010rates}, Lemma 6.1] give 
\begin{align*} 
E\left(\Fdiff\right) &\le \dfrac{h_{n}^{2}}{2}\dfrac{\sum\limits_{i=1}^{n}\dfrac{1}{n}\left(\dfrac{h_{i}}{h_{n}}\right)^{3- \ell} \left\lbrace \Big[ \int t^{2} K(t)dt \left( \dfrac{\partial^2 G}{\partial x^2} (x,y) - F^{x}(y) f''(x) \right) + \int v^{2} K_{0}(v) dv \dfrac{\partial^2 G}{\partial y^2} (x,y) \Big] + o(1) \right\rbrace}{\sum\limits_{i=1}^{n}\dfrac{1}{n}\left(\dfrac{h_{i}}{h_{n}}\right)^{1- \ell} \int K(t) f(x) dt}\\
& \le C h_{n}^{2} \dfrac{\beta_{n,3- \ell}}{\beta_{n, 1 -\ell}}.
\end{align*}

Under assumption (K.4), we obtain
$$\limsup_{n\to\infty}h_{n}^{-2}\left|E\left(\Fdiff\right)\right|\le C\,\frac{\beta_{3-\ell}}{\beta_{1-\ell}}<\infty.$$

Thus, assumption (K.3) provides
$$I_{2}=O\left(\sqrt{nh_{n}^{5}}\right)=o(1).$$

\medskip
Finally, from the terms $F_{D,\ell}(y)$, $I_{1}$ and $I_{2}$, the claimed result follows by applying Slutsky theorem.

\subsection*{Proof of Theorem \ref{thmq}}
Set $q=q_{\alpha}(x)$ and, for fixed $t\in\mathbb{R}$, $y_{n}=q+\dfrac{t}{\sqrt{nh_{n}}}$. 

Since $y\mapsto F_{n,\ell}(y)$ is nondecreasing and continuous, on the event $\left\{F_{D,\ell}>0\right\}$ we have
$$\left\{q_{n,\alpha}(x)\le y_{n}\right\}=\left\{F_{n,\ell}(y_{n})\ge\alpha\right\},$$
and $P\left(F_{D,\ell}>0\right)\to 1$ because $F_{D,\ell}\to 1$ in probability. Therefore
\begin{align*}
P\left(\sqrt{nh_{n}}\left(q_{n,\alpha}(x)-q\right)\le t\right)
&=P\left(F_{n,\ell}(y_{n})\ge\alpha\right)+o(1)\\
&=P\left(\sqrt{nh_{n}}\left(F_{n,\ell}(y_{n})-F^{x}(y_{n})\right)\ge\sqrt{nh_{n}}\left(\alpha-F^{x}(y_{n})\right)\right)+o(1).
\end{align*}
Since $F^{x}(q)=\alpha$, assumption (K.7) gives
$$\sqrt{nh_{n}}\left(\alpha-F^{x}(y_{n})\right)=-\sqrt{nh_{n}}\left(F^{x}\left(q+\frac{t}{\sqrt{nh_{n}}}\right)-F^{x}(q)\right)\longrightarrow -t\,f^{x}(q).$$

Now, the fact that when the fixed point $y$ is replaced by the sequence $y_{n}\to q$, the bounds on $I_2$ and $|W_i|$ do not depend on $y$, and $F_{D,\ell}$ does not
involve $y$.

 By continuity,
$$E\Big(\left(H \left( \dfrac{y_n-Y}{h_i} \right)-F^{x}(y_n)\right)^2\mid X=x-h_iu\Big)\to\alpha(1-\alpha),$$
so the variance tends to $\sigma_\ell^2(q)>0$, the proof of Theorem \ref{thm} remains valid 
\begin{equation}\label{cltyn}
\sqrt{nh_{n}}\left(F_{n,\ell}(y_{n})-F^{x}(y_{n})\right)\longrightarrow\mathcal{N}\left(0,\sigma_{\ell}^{2}(q)\right),\quad\text{in law},
\end{equation}
where
$$\sigma_{\ell}^{2}(q)=\frac{\beta_{1-2\ell}}{\beta_{1-\ell}^{2}}\cdot\frac{\alpha(1-\alpha)}{f(x)}\int K^{2}(u)\,du .$$

Finally, let $Z\sim\mathcal{N}\left(0,\sigma_{\ell}^{2}(q)\right)$. And Slutsky theorem,
$$\sqrt{nh_{n}}\left(F_{n,\ell}(y_{n})-F^{x}(y_{n})\right)-\sqrt{nh_{n}}\left(\alpha-F^{x}(y_{n})\right)\longrightarrow Z+t\,f^{x}(q),\quad\text{in law},$$
and $0$ is a continuity point of the law of $Z+t\,f^{x}(q)$. Hence
$$\lim_{n\to\infty}P\left(\sqrt{nh_{n}}\left(q_{n,\alpha}(x)-q\right)\le t\right)=P\left(Z\ge -t\,f^{x}(q)\right)=\Phi\left(\frac{t\,f^{x}(q)}{\sigma_{\ell}(q)}\right),$$
where $\Phi$ is the standard normal distribution function. 

This holds for every $t\in\mathbb{R}$, and $\Phi\left(t\,f^{x}(q)/\sigma_{\ell}(q)\right)$ is the distribution function of $\mathcal{N}\left(0,\sigma_{\ell}^{2}(q)/\left(f^{x}(q)\right)^{2}\right)$. Since $\sigma_{\ell}^{2}(q)/\left(f^{x}(q)\right)^{2}=\sigma_{\ell,\alpha}^{2}$, the proof is complete.

\end{document}